\documentclass[11pt]{paper}
\usepackage[a4paper, margin=25mm]{geometry}
\usepackage[english]{babel}

\usepackage[utf8x]{inputenc}
\usepackage{amsmath, amsthm, amssymb}
\usepackage{mathtools}
\usepackage[nobysame,initials]{amsrefs}
\usepackage{nameref,hyperref,cleveref}
\usepackage{dsfont,bbm}
\usepackage{graphicx}
\usepackage{xcolor}
\usepackage{textcomp}
\usepackage{comment}

\usepackage{tikz}
\usetikzlibrary{arrows.meta}
\usepackage{wrapfig}
\usepackage{pdfpages}
\usepackage{comment}

\usepackage{enumitem}
\setlist[enumerate]{label=\roman*)}
\setlist[itemize]{label=-}

\title{Zero-cell limit and a critical transition for spherical random disc-polygons}

\author{Kinga Nagy \thanks{Osnabrück University, Germany. kinga.nagy@uni-osnabrueck.de}, 
Christoph Thäle \thanks{Ruhr University Bochum, Germany. christoph.thaele@rub.de}}
\date{\today}

\theoremstyle{plain}
\newtheorem{theorem}{Theorem}
\newtheorem{lemma}[theorem]{Lemma}

\newtheorem{proposition}[theorem]{Proposition}

\theoremstyle{definition}

\Crefname{claim}{Claim}{Claims}
\crefname{appendix}{Appendix}{Appendices}
\Crefname{appendix}{Appendix}{Appendices}

\newcommand{\EE}{\mathbb{E}}
\newcommand{\PP}{\mathbb{P}}

\newcommand{\conv}{{\rm conv }}

\renewcommand{\S}{\mathbb S}
\DeclareMathOperator{\Area}{\mathsf{A}}
\DeclareMathOperator{\Per}{\mathsf{P}}

\renewcommand{\l}{\left}
\renewcommand{\r}{\right}

\newcommand{\dd}{{\rm d}}
\newcommand{\eps}{\varepsilon}

\newcommand{\caseif}{\text{if }}

\newcommand{\sph}{\mathrm{sph}} 
\newcommand{\north}{\mathrm{p}} 

\newcommand{\R}{\mathbb{R}}

\makeatletter
\renewcommand{\@fnsymbol}[1]{\!\@alph{#1}}
\makeatother

\begin{document}

\maketitle

\begin{abstract}
We consider the $r$-spindle convex hull of $n$ independent uniform random points in a spherical disc of radius $r\in(0,\pi/2]$. We show that the rescaled gnomonic image of its spherical $r$-dual converges in distribution to a dilate of the zero cell of a stationary and isotropic Poisson line tessellation. This yields joint distributional limit theorems for the area and perimeter deviations of the random disc-polygon from the underlying spherical disc. In particular, the perimeter deviation is of order $n^{-1}$ for $r<\pi/2$, but of order $n^{-2}$ for $r=\pi/2$. We describe the transition between these two regimes by allowing the radius to depend on $n$. In the critical window, where the radius approaches that of a hemisphere with speed $n^{-1}$, the rescaled perimeter deviation converges in distribution to the sum of the area of the zero cell of a Poisson line tessellation and a non-negative multiple of its perimeter.
\end{abstract}
\vspace{-0.6cm}
\vspace{-0.5cm}

\section{Introduction}

A classical model of random polygons, going back to the seminal work
of R\'enyi and Sulanke \cite{RenyiSulanke1963}, is obtained by sampling
$n$ independent uniform points from a convex disc $K\subset\R^2$
and taking their convex hull $K_n$. We refer the reader to
\cite{Reitzner2010} for an overview of the topic.
The corresponding model of random spherical polytopes
was studied in \cite{BHRS2017}, where the hemisphere
was shown to exhibit different asymptotic behaviour
from spherical convex bodies contained in an open
hemisphere.

A natural extension of classical convexity is ball- or spindle
convexity \cite{BLNP07}, where convex sets are replaced by
intersections of discs of a fixed radius $r$.
{Random disc-polygons in the Euclidean plane have been
studied, for example, in \cite{FodorKeveiVigh2014}.}
This notion extends to the sphere, with $r=\pi/2$ corresponding to
classical spherical convexity and $r<\pi/2$ to proper
spindle convexity. In this paper, we consider random spherical
disc-polygons obtained as the $r$-spindle convex hulls of independent
uniform points in a spherical disc of radius $r$.

Poisson line tessellations are another classical model in stochastic
geometry. A stationary Poisson line process partitions the plane into
convex polygonal cells, forming a Poisson line tessellation.
Of particular interest to us is the zero cell, that is, the almost surely
unique cell containing the origin in its interior.
For a detailed introduction to Poisson line tessellations and their higher-dimensional counterparts, we refer the reader to \cite{HugSchneider2024}.

The gnomonic projection provides a natural connection between
spherical and Euclidean convexity. In particular, it is known
that the suitably rescaled spherical polar of the convex hull
of independent uniform points in a hemisphere converges in
distribution to the zero cell $Z_0$ of a stationary and isotropic
Poisson line tessellation, see \cite{KMTT2019}.
{Related zero-cell limits for intersections of random sets
and strongly convex hulls in Euclidean space were established
in \cites{RicheySarkar2022,MarynychMolchanov2022}.
Extensions to more general classes of random intersections
and convexity structures can be found in
\cites{KabluchkoMarynychMolchanov2025,Visona2025}.}
The spherical polar is the intersection of hemispheres centred
at the sample points. This construction extends naturally to
spherical spindle convexity by replacing hemispheres with
spherical discs of radius $r$. Our first goal is to establish
an analogous limit theorem for the resulting $r$-dual.
We show that its suitably rescaled gnomonic image converges
in distribution to a deterministic multiple of $Z_0$ as
the sample size tends to infinity.

We use this convergence to derive limit theorems for geometric
functionals of random spherical disc-polygons. Previous work
\cites{NagyVigh2024,NagyVigh2026} established asymptotic formulas
for the expected area and perimeter deviations from the underlying
spherical disc. {In particular, the expected perimeter
deviation has different asymptotic orders for $0<r<\pi/2$
and $r=\pi/2$.}
We show that these two regimes are connected by a
{critical transition} when the radius
{$r_n$} approaches $\pi/2$ as the sample size $n$
increases. In particular, we identify the limiting distribution
in the critical window, where the difference $\pi/2-r_n$
is of order $n^{-1}$.

\section{Preliminaries}\label{sec:Prelim}

\paragraph{Notation}

We work first on the unit sphere $\S^2$, considered as a subset of $\R^3$. We write $\|x-y\|$ for the Euclidean distance of points $x,y\in \R^3$, and $d_\sph(x,y)\coloneq \arccos \langle x,y\rangle$ for the spherical distance of $x,y\in \S^2$, where $\langle\cdot,\cdot\rangle$ is the Euclidean scalar product in $\R^3$.
By a spherical convex body we understand a geodesically convex subset of $\S^2$ which is contained in an open hemisphere and has nonempty interior. The area and the perimeter of a spherical convex body $K$ are denoted by $\Area_\sph(K)$ and $\Per_\sph(K)$. We write $B_\sph(x,r)\subset \S^2$ for the closed disc of spherical radius $r \in (0,\pi/2]$ and centre $x\in \S^2$ (we will refer to this as a spherical $r$-disc).
Throughout the paper, we fix a point (e.g.\ north pole) $\north\in \S^2$, and write $D_r\coloneq B_\sph(\north,r)$.
We also work in the tangent plane $E:=\north^\perp$ of $\S^2$ at $\north$. In that tangent plane, which we may identify with $\R^2$, we use the notation $\Area(K)$ and $\Per(K)$ for the area and the perimeter of a convex body $K\subset E$, and write $B(x,r)$ for the closed disc with radius $r>0$ and centre $x\in E$.

\paragraph{Spherical spindle convexity and duality}

Fix $r\in(0,\pi/2]$. For $H\subset\S^2$, its spherical
$r$-hull is defined by
\[
\conv_r(H)\coloneq
\bigcap_{\substack{x\in\S^2\\H\subset B_\sph(x,r)}}
B_\sph(x,r).
\]
The set $H$ is called spherically $r$-spindle convex
if $H=\conv_r(H)$. If no spherical $r$-disc contains $H$, we set
$\conv_r(H)=\S^2$. The spherical $r$-hull of finitely many points is called a spherical $r$-polygon.
Equivalently, such a set can be written as the intersection of finitely many spherical $r$-discs. 
Consequently, the edges and vertices can be defined analogously to classical Euclidean polygons.

The spherical $r$-dual of a set $H\subset \S^2$ is defined as
\[H^r \coloneq \{y\in \S^2 \colon H\subset B_\sph(y,r)\} = \bigcap_{x\in H} B_\sph(x,r).\]
That is, $H^r$ is the set of the centres of all spherical $r$-discs containing $H$. 
By \cite[Lemma~5]{NagyVigh2026}, if $K\subset \S^2$ is spherically $r$-spindle convex, the area and perimeter of $K^r$ can be expressed as a function of the area and perimeter of $K$. We discuss this later in the proofs, see \eqref{eq:geometric_dual} below.

\paragraph{Gnomonic projection}

Recall that $\north \in \S^2$ denotes a fixed point, and let $E=\north^\perp$ be the tangent plane of $\S^2$ at $\north$. Also, let $\S_\north:=\{x\in\S^2:\langle x,\north\rangle>0\}$ be the open hemisphere centred at $\north$. 
The gnomonic projection $g_\north:\S_\north\to E$ and its inverse are given by
\[
g_\north (y) = \frac{y}{\langle y, \north \rangle} - \north\quad(y\in\S_\north) \qquad \text{ and }\qquad g_\north^{-1} (w) = \frac{\north + w}{\sqrt{1+\|w\|^2}}\quad(w\in E).
\]
The gnomonic projection behaves well with regard to the notion of convexity. Namely, the gnomonic projection of a spherical convex disc in $\S_\north$ is a convex disc in $E$.

\paragraph{Point processes}

Consider a locally compact Polish space $\mathbb X$, and let $\lambda$ be a locally-finite measure on $\mathbb X$. By a point process on $\mathbb X$ we understand a locally finite integer-valued random measure on $\mathbb X$. Let $n\geq 1$ and $\mathbf Q_n$ be a probability measure on $\mathbb X$. Further, let $X_1,\ldots,X_n$ be independent random elements with distribution $\mathbf Q_n$. The point process $\xi=\sum_{i=1}^n\delta_{X_i}$ is called a binomial point process of size $n$ with sampling distribution $\mathbf Q_n$. Furthermore, by a Poisson point process on $\mathbb X$ with intensity measure $\lambda$ we understand a point process with the following two properties, see \cite{bookLP18}:
\begin{itemize}
    \item[(i)] for each Borel set $B\subset\mathbb X$ the random variable $\eta(B)$ has a Poisson distribution with mean $\lambda(B)$;
    \item[(ii)] for any $n\geq 2$ and disjoint Borel sets $B_1,\ldots,B_n\subset\mathbb X$ the random variables $\eta(B_1),\ldots,\eta(B_n)$ are independent.
\end{itemize}
We recall that a sequence of locally finite measures $(\mu_n)_{n\geq 1}$ on $\mathbb X$ converges vaguely to a locally finite measure $\mu$ if $\int_{\mathbb X} f\,d\mu_n\to\int_{\mathbb X} f\,d\mu$ for every continuous function $f:\mathbb X\to\R$ with compact support. Convergence in distribution of a sequence of point processes $(\xi_n)_{n\geq 1}$ to a point process $\xi$ with respect to the vague topology is denoted by $\xi_n\xrightarrow{d}\xi$. For background on convergence of point processes,
we refer the reader to \cite[Chapter~3]{Resnick1987}.

\paragraph{The zero cell of Poisson line tessellations}

Let $\eta$ be a Poisson point process on $(0,\infty)\times \S^1$ with intensity measure $\lambda_1\otimes \sigma$, where $\lambda_1$ is the Lebesgue measure on $(0,\infty)$ and $\sigma$ the probability Haar measure on $\S^1$. Each atom $(s,v)$ of $\eta$ corresponds to a random line in the plane with distance $s$ from the origin and unit normal $v$ pointing from the origin towards the line. The collection of all these lines decomposes the plane into a collection of random polygonal cells, which is known as the (stationary and isotropic) Poisson line tessellation, see \cite{HugSchneider2024}. The zero cell $Z_0$ of the Poisson line tessellation is the almost surely unique tessellation cell which contains the origin in its interior. In other words,
\begin{equation}\label{eq:def_zero_cell}
Z_0
\coloneq \bigcap_{(s,v)\in \eta} \{z\in\R^2 \colon \langle z,v\rangle \leq s.\}    
\end{equation}

\paragraph{Convergence of random sets}

Let $\mathcal{K}(E)$ be the space of nonempty compact convex subsets of $E=\north^\perp$. We equip $\mathcal{K}(E)$ with the Hausdorff metric $d_H$ and the corresponding Borel $\sigma$-field. By a random compact convex set we understand a random element, defined on some underlying probability space, taking values in the measurable space $\mathcal{K}(E)$. We say that a sequence $(K_n)_{n\geq 1}$ of random compact convex sets in $\mathcal{K}(E)$ converges in distribution to a random compact convex set $K\in\mathcal{K}(E)$, provided that $\EE f(K_n)\to \EE f(K)$ for all bounded continuous functions $f:\mathcal{K}(E)\to\R$. We indicate this by writing $K_n\overset{d}{\to}K$. 
For background on convergence in distribution of random
elements in metric spaces, we refer to
\cite{Billingsley1999}.

\section{Main results}

\begin{figure}[t]
    \centering    \includegraphics[width=\linewidth]{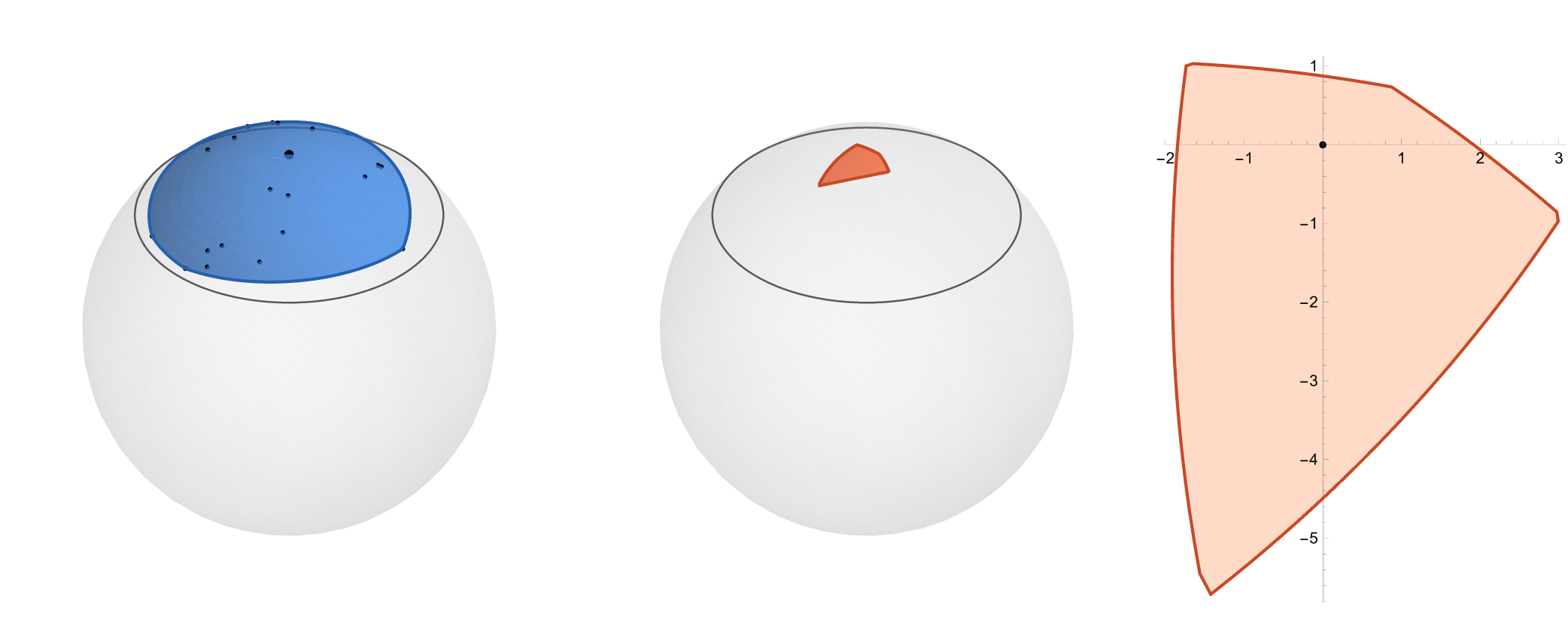}
    \caption{A realisation of the random spherical disc-polygon $K_{n,r}$ (in blue, left panel), its spherical $r$-dual $L_{n,r}$ (in red, middle panel), and the rescaled gnomonic image $ng_\north(L_{n,r})$ in the tangent plane $E=\north^\perp$ (in orange, right panel). The sample points are shown in black.}
    \label{fig:simulation}
\end{figure}

Fix $r\in(0,\pi/2]$ and $n\geq 3$. Further, let $X_1,\ldots, X_n$ be independent random points which are uniformly distributed in $D_r  = B_\sph(\north, r)$. We note that the distribution of $X_1,\ldots,X_n$ implicitly depends on $r$, but we suppress this dependence in our notation. The main objects we study are the spherical $r$-hull of $X_1,\ldots,X_n$ and its spherical $r$-dual, which we denote by
\[
K_{n,r}\coloneq \conv_r\{X_1,\ldots, X_n\} \qquad \text{ and }\qquad L_{n,r} \coloneq K_{n,r}^r = \bigcap_{i=1}^n B_\sph(X_i,r),
\]
see Figure \ref{fig:simulation}. 
We note that $L_{n,r}$ is not necessarily contained in the open hemisphere centred at $\north$, so its gnomonic projection $g_\north(L_{n,r})$ need not be well-defined. However, we shall show that $\PP(L_{n,r}\subseteq\S_\north)\to 1$ as $n\to\infty$, where we recall that $\S_\north$ is the open hemisphere centred at $\north$. On the exceptional event we simply define $g_\north(L_{n,r}):=\{0\}$. This convention allows us to regard $g_\north(L_{n,r})$ as a random element in $\mathcal{K}(E)$ for every $n$.

Our first result establishes the convergence of the rescaled gnomonic projection of the spherical $r$-dual $L_{n,r}$ to the zero cell $Z_0$ of a Poisson line tessellation in the tangent plane $E=\north^\perp$ as defined in the previous section.

\begin{theorem}\label{thm:zero_cell} 
Let $r\in (0,\pi/2]$ be fixed, and $(r_n)_{n\geq 3}$ a sequence in $(0,\pi/2]$ with $r_n\to r$ as $n\to \infty$. Then
\[
n g_\north(L_{n,r_n}) \xrightarrow{d} \tan(r/2) Z_0,\qquad n\to\infty.
\]
\end{theorem}

Our second set of result concerns the area- and perimeter deviation of the random spherical disc--polygon $K_{n,r}$ from the circular disc $D_r$, denoted by 
\[\Delta \Area_{n,r} \coloneq \Area_\sph(D_r)-\Area_\sph(K_{n,r})
\qquad \text{ and } \qquad 
 \Delta \Per_{n,r} \coloneq \Per_\sph(D_r)-\Per_\sph(K_{n,r}).\]
 These random variables satisfy the following joint limit theorem.
 
\begin{theorem}\label{thm:geometric_fixed_radius} 
    For fixed $0<r<\pi/2$,
    \[ \big(n \Delta \Area_{n,r},\, n \Delta \Per_{n,r}\big)
    \xrightarrow{d}
    \big((1-\cos r) \Per(Z_0),\, (1-\cos r) \cot r \Per(Z_0)\big),\qquad n\to\infty.\]
    For $r=\pi/2$, we have
    \[\big(n \Delta \Area_{n,r},\, n^2 \Delta \Per_{n,r} \big) 
    \xrightarrow{d}
    \big(\Per(Z_0),\, \Area(Z_0)\big),\qquad n\to\infty.\]
\end{theorem}

Observe that at $r=\pi/2$, not only does the normalisation
of the perimeter deviation change, but its limiting
distribution is governed by the area of the zero cell
rather than its perimeter.
Our next result describes the transition between these
two regimes by considering sequences of radii converging
to $\pi/2$.

\begin{theorem}\label{thm:geometric_threshold_window}
Let $r_n=\pi/2-\delta_n\in(0,\pi/2]$ be a sequence with $\delta_n \geq 0$ and $\delta_n\to 0$ as $n\to \infty$.
If $n\delta_n \to a\in [0,\infty)$, then 
\[\big(n \Delta \Area_{n,r_n},\, n^2 \Delta \Per_{n,r_n} \big) 
    \xrightarrow{d}
    \big(\Per(Z_0),\, \Area(Z_0) + a \Per(Z_0)\big),\qquad n\to\infty.\]
If on the other hand $n\delta_n\to\infty$, then
\[\l(n \Delta \Area_{n,r_n},\, \frac{n}{\delta_n} \Delta \Per_{n,r_n} \r) 
    \xrightarrow{d}
    \big(\Per(Z_0),\, \Per(Z_0)\big),\qquad n\to\infty.\]
\end{theorem}

Although we do not investigate moment convergence in
this paper, we compare our distributional limits with
the known asymptotic formulas for the corresponding
expectations. By \cite[Theorem~6.1.9]{HugSchneider2024},
\[
\EE\Area(Z_0)=2\pi^3
\qquad\text{and}\qquad
\EE\Per(Z_0)=\pi^3.
\]
On the other hand, by
\cite[Theorem~2.1]{NagyVigh2024} and
\cite[Theorem~2]{NagyVigh2026},
\[
n\EE\Delta\Area_{n,r}
\longrightarrow
(1-\cos r)\pi^3
\]
and
\[
\begin{cases}
\phantom{^2} n\EE\Delta\Per_{n,r}
\longrightarrow
(1-\cos r)\cot r\,\pi^3,
& \caseif r\in(0,\pi/2),\\
n^2\EE\Delta\Per_{n,r}
\longrightarrow 2\pi^3,
& \caseif r=\pi/2.
\end{cases}
\]
These formulas agree with the expectations of the
limiting random variables in
\Cref{thm:geometric_fixed_radius}.


Finally, we briefly discuss higher-dimensional extensions
of our results. Spherical spindle convexity on $\S^{d-1}$
can be defined analogously to the planar case, although
the geometry of the resulting ball-polyhedra is more involved.
For background on Euclidean ball-convexity, we refer the
reader to \cite{BLNP07}. The zero-cell limit in
\Cref{thm:zero_cell} extends naturally to arbitrary dimensions,
with the stationary and isotropic Poisson line tessellation replaced by a stationary and isotropic Poisson
hyperplane tessellation in the tangent space.
The situation is more delicate for geometric functionals.
Our proofs rely on explicit identities relating the area
and perimeter of a spherical spindle convex disc to those
of its $r$-dual. These identities are specific to dimension
two and do not extend directly to higher dimensions.
Consequently, higher-dimensional analogues of our
functional limit theorems require a different approach.

\section{Proof of the zero cell limit}

\begin{wrapfigure}[13]{r}{0.5\textwidth}
\vspace{-0.7\baselineskip}
\centering
\begin{tikzpicture}[
    scale=1.25,
    >=Latex,
    line cap=round
]
\def\rad{1.7}

\coordinate (N) at (90:\rad);
\coordinate (X) at (115:\rad);
\coordinate (P) at (145:\rad);
\coordinate (Q) at (35:\rad);

\fill[black!9]
    (P) arc[start angle=145,end angle=35,radius=\rad]
    -- cycle;
\draw[gray!65] (0,0) circle (\rad);
\draw[dashed,gray] (P)--(Q);

\draw[thin,gray] (0,0)--(N) (0,0)--(P);
\draw[very thick]
    (N) arc[start angle=90,end angle=145,radius=\rad];
\draw[line width=1.4pt]
    (X) arc[start angle=115,end angle=145,radius=\rad];

\draw[<->]
    (116:1.91)
    arc[start angle=116,end angle=144,radius=1.91];
\node[left] at (133:2.05) {$t$};

\draw[->,thin]
    (90:0.66)
    arc[start angle=90,end angle=143,radius=0.66];
\node at (120:0.91) {$r_n$};

\fill (N) circle (1.5pt);
\fill (X) circle (1.5pt);
\fill (P) circle (1.5pt);

\node[above right=1pt] at (N) {$\north$};
\node[below right=-0.1pt] at (X) {$x_n(t,v)$};

\draw[->,thin]
    (-0.10,1.72)--(-0.66,1.72);
\node[above=1pt] at (-0.33,1.72) {$-v$};

\node[right=2pt] at (Q) {$\partial D_{r_n}$};
\node at (0.77,1.15) {$D_{r_n}$};
\node at (0,-0.83) {$\S^2$};

\end{tikzpicture}
\vspace{-0.5\baselineskip}
\caption{Illustrating the
coordinates $(t,v)$.}
\label{fig:boundarycoords}
\end{wrapfigure}
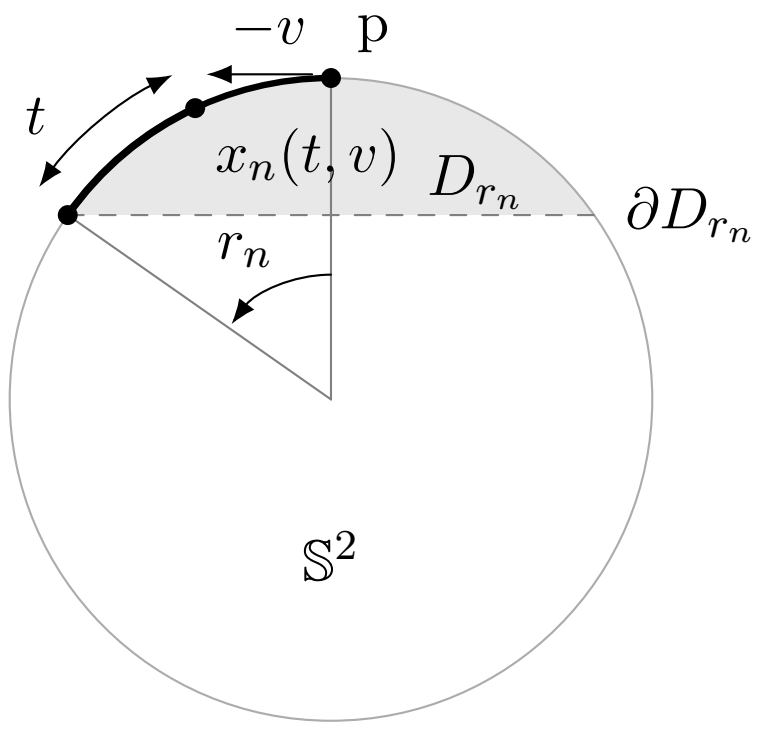
Throughout the proof, we assume that
$r_n\to r\in(0,\pi/2]$ as $n\to\infty$.
We first parametrise the sample points
$X_1,\ldots,X_n$ in terms of their spherical
distance from the boundary of $D_{r_n}$ and
their direction relative to $\north$.
For $t\in[0,r_n]$ and $v\in\S^1$, let
\[
x_n(t,v)\coloneq
\cos(r_n-t)\north-\sin(r_n-t)v.
\]
Then $x_n(t,v)\in D_{r_n}$, its spherical
distance from the boundary of $D_{r_n}$
equals $t$, and $-v$ is its radial direction
relative to $\north$, see \Cref{fig:boundarycoords}.
Apart from the point $\north$, this gives a
unique representation of every point in
$D_{r_n}$.

Writing $(T_i,V_i)$ for the coordinates of $X_i$, $i=1,\ldots,n$, we observe that $T_i$ and $V_i$ are independent and that $V_i$ is uniformly distributed on $\S^1$. Moreover, for $0\le t\le r_n$,
$$
\PP(T_i\ge t)=\frac{\Area_\sph(D_{r_n-t})}{\Area_\sph(D_{r_n})}=\frac{1-\cos(r_n-t)}{1-\cos r_n},
$$
implying that $T_i$ has density
\[
f_{T}(t) = \frac{\sin(r_n-t)}{1-\cos r_n},
\qquad 0\le t\le r_n.
\]
We now consider the point process of rescaled boundary distances and directions,
$$
\xi_n\coloneq \sum_{i=1}^n\delta_{(nT_i,V_i)}
$$
on $[0,\infty)\times\S^1$. The next lemma shows that $\xi_n$ converges to a Poisson point process. 
Recall that we denote by $\sigma$ the uniform distribution on $\S^1$.

\begin{lemma}\label{lem:Poisson_limit}
If $r_n\to r\in(0,\pi/2]$, then $\xi_n\xrightarrow{d}\eta_r$ as $n\to \infty$, where $\eta_r$ is a Poisson point process on $[0,\infty)\times\S^1$ with intensity measure $\cot(r/2)\,\lambda_1\otimes\sigma$.
\end{lemma}
\begin{proof}
The point process $\xi_n$ is a binomial point process
of size $n$ with sampling distribution $\mathbf Q_n$ as introduced in Section \ref{sec:Prelim}.
Using the independence of $T_i$ and $V_i$, $i=1,\ldots,n$, the measure $n\mathbf Q_n$ has density
$$
(s,v)\mapsto f_T(s/n)\mathbf{1}\{0\le s\le nr_n\} = 
\frac{\sin(r_n-s/n)}{1-\cos r_n}
\mathbf{1}\{0\le s\le nr_n\}
$$
with respect to $\lambda_1\otimes\sigma$. Since $r_n\to r>0$, this density converges uniformly on compact subsets of
$[0,\infty)\times\S^1$ to
$$
\frac{\sin r}{1-\cos r}=\cot(r/2).
$$
Consequently, $n\mathbf Q_n$ converges vaguely to $\cot(r/2)\,\lambda_1\otimes\sigma$, and the assertion follows from Poisson convergence criterion \cite[Proposition~3.21]{Resnick1987}.
\end{proof}

\begin{proof}[Proof of \Cref{thm:zero_cell}]
Denote by $Z_0^r$ the zero cell of the Poisson line
tessellation induced by the Poisson point process
$\eta_r$ from \Cref{lem:Poisson_limit}.
By the scaling property of Poisson line tessellations,
\begin{equation}\label{eq:Z_0_scaling}
Z_0^r\overset{d}{=}\tan(r/2)Z_0.    
\end{equation}
By \Cref{lem:Poisson_limit} and the Skorohod
representation theorem
\cite[Theorem~6.7]{Billingsley1999},
we may work on a common probability space on which
$\xi_n\to\eta_r$ vaguely almost surely.

We fix a realisation for which $Z_0^r$ is a compact
polygon containing the origin in its interior, and
$\eta_r$ is simple. Choose $R>0$ sufficiently large
that $Z_0^r\subset B(0,R/4)$ and no point of $\eta_r$
has first coordinate equal to $R$.
Let $(s_1,v_1),\ldots,(s_m,v_m)$ be the points of
$\eta_r$ with first coordinate smaller than $R$,
and define
\[
Q_R\coloneq
\bigcap_{j=1}^m
\{z\in\R^2:\langle z,v_j\rangle\le s_j\}.
\]

We claim that $Q_R=Z_0^r$. Indeed, for
$z\in B(0,R)$ and $s\geq R$, we have
$\langle z,v\rangle\leq s$ for every $v\in\S^1$.
If there
were a point $z\in Q_R$ with $\|z\|>R$, then, by convexity
and since $0\in Q_R$, the point $Rz/\|z\|$ would belong to
$Q_R\cap B(0,R)=Z_0^r$. This contradicts our assumption
that $Z_0^r\subset B(0,R/4)$.
Consequently,
\[
Q_R\cap B(0,R)
=
Z_0^r\cap B(0,R)
=
Z_0^r.
\]
By the almost sure vague convergence of $\xi_n$
to $\eta_r$, the simplicity of $\eta_r$, and the
absence of points with first coordinate equal to
$R$, for all sufficiently large $n$ there are
exactly $m$ points of $\xi_n$ with first
coordinate smaller than $R$. These points can
be labelled $(s_{j,n},v_{j,n})$, $j=1,\ldots,m$,
such that $(s_{j,n},v_{j,n})\to(s_j,v_j)$
as $n\to\infty$ for every $j=1,\ldots,m$.


Recall that the object of interest is the random set
$n g_\north(L_{n,r_n})$, whenever the gnomonic
projection exists. We first consider 
\[
L_{n,r_n}'
\coloneq
L_{n,r_n}\cap
B_\sph(\north,\arctan(R/n)),
\]
whose gnomonic projection is always well-defined.
Since $n g_\north\big(B_\sph(\north,\arctan(R/n))\big)=B(0,R)$,
we have
\[
g_\north(L_{n,r_n}')
=
\bigcap_{i=1}^n
g_\north\big(
B_\sph(X_i,r_n)
\cap B_\sph(\north,\arctan(R/n))
\big).
\]
We now express the condition
$z\in n g_\north(L_{n,r_n}')$ in terms of the
coordinates $(s_i,v_i)$ of the sample points.
For $x\in D_{r_n}$ and $z\in E$, we have
\[
z\in n g_\north\big(
B_\sph(x,r_n)\cap
B_\sph(\north,\arctan(R/n))
\big)
\]
if and only if
\[
y\coloneq g_\north^{-1}(z/n)
=\frac{\north+z/n}{\sqrt{1+\|z\|^2/n^2}}
\in B_\sph(x,r_n)\cap
B_\sph(\north,\arctan(R/n)).
\]
Equivalently, we have $\|z\|\leq R$ (from the containment in $B_\sph(\north,\arctan R/n)$), and $\langle x, y\rangle \geq \cos r_n$ with the point $y$ above (from the containment in the $r_n$-disc around $x$). 
    If $x$ is described by the parameters $(t,v) = (s/n,v)\in [0,r_n]\times \S^1$, then the latter is equivalent to the inequality
    \[ \cos(r_n-s/n)-\frac{\sin(r_n-s/n)}{n}\langle z,v\rangle \ge\cos r_n \sqrt{1+|z|^2/n^2},\]
    or $\langle z,v \rangle \leq b_{n,r_n}(s,z)$
    with 
    \begin{equation}\label{eq:b-def}
     b_{n,r_n}(s,z) = \frac{n}{\sin(r_n-s/n)}
     \left[\cos(r_n-s/n)-\cos r_n \sqrt{1+|z|^2/n^2}\right]
    \end{equation}
    if $s/n\neq r_n$. For uniform points in $D_r$, this holds almost surely.
   
    The following lemma determines the asymptotic behaviour of $b_{n,r_n}(s,z)$ as $n\to \infty$.
    
    \begin{lemma}\label{lem:linear}
    Fix $r\in(0,\pi/2]$ and $r_n\to r$ as $n\to\infty$. 
    Then, for every fixed $R>0$, uniformly in $s\in[0,R]$ and $|z|\leq R$,
    \begin{equation*}
     b_{n,r_n}(s,z)
     = s + \frac{\cot r_n}{2n}(s^2-|z|^2) + O_{r,R}(n^{-2})
    \end{equation*}
    as $n\to \infty$. 
    In particular $b_{n,r_n}(s,z)\to s$ uniformly on these sets. 
    \end{lemma}
    \begin{proof}
    Expanding the expressions in \eqref{eq:b-def}, we have
    \begin{align*}
    \cos(r_n-s/n)&=\cos r_n+\frac{s}{n}\sin r_n-\frac{s^2}{2n^2}\cos r_n+O(n^{-3}),\\
    \cos r_n\sqrt{1+|z|^2/n^2}&=\cos r_n+\frac{|z|^2}{2n^2}\cos r_n+O(n^{-4}),\\
    \sin(r_n-s/n)&=\sin r_n-\frac{s}{n}\cos r_n+O(n^{-2})
    \end{align*}
    as $n\to \infty$.
    Here all remainders are uniform, since $r_n\to r>0$ and $s,z$ range over a compact set. Thus the numerator of \eqref{eq:b-def} is
    \[
     s\sin r_n-\frac{\cos r_n}{2n}(s^2+|z|^2)+O(n^{-2}),
    \]
    and division by the expanded denominator yields
    \[
     b_{n,r_n}(s,z) = s+\frac{\cot r_n}{n}s^2
     -\frac{\cot r_n}{2n}(s^2+|z|^2)+O(n^{-2}),
    \]
    which is the expression stated in the lemma. 
    \end{proof}

We continue the proof of \Cref{thm:zero_cell}. We first observe that the points $(s,v)$ of $\xi_n$
with $s\geq R$ impose no additional constraints on
$n g_\north(L_{n,r_n}')$.
Indeed, for $z\in B(0,R)$ and $s\geq R$, we have
\[
d_\sph(\north,g_\north^{-1}(z/n))
=\arctan(\|z\|/n)\leq R/n \leq s/n.
\]
Since $d_\sph(\north,x_n(s/n,v))=r_n-s/n$,
the spherical triangle inequality yields
\[
d_\sph(g_\north^{-1}(z/n),x_n(s/n,v))
\leq r_n.
\]
Now, let $z\in B(0,R)$, and $z_n\to z$ with $z_n\in n g_\north (L_{n,r_n}')$. 
Then 
\begin{equation}\label{eq:constraint}
    \langle z_n,v_{j,n}\rangle \leq b_{n,r_n}(s_{j,n},z_n), \quad j=1,\ldots, m. 
\end{equation}
Passing to the limit as $n\to\infty$ and using
\Cref{lem:linear}, we obtain
\[
\langle z,v_j\rangle\le s_j,
\qquad j=1,\ldots,m.
\]
Hence $z\in Q_R=Z_0^r$.
Since $Z_0^r\subset B(0,R/4)$, the preceding
argument also shows that, for all sufficiently
large $n$, every point $z_n\in B(0,R)$ satisfying
\eqref{eq:constraint} belongs to $B(0,R/2)$. 
Indeed, otherwise a convergent subsequence
would yield a point of $Z_0^r$ with norm
at least $R/2$, a contradiction.

We next show that, for all sufficiently large $n$,
the intersection with
$B_\sph(\north,\arctan(R/n))$ does not change
$L_{n,r_n}$.
Suppose that $L_{n,r_n}$ contains a point outside
this disc. Since $L_{n,r_n}$ is spherically
convex and contains $\north$, it also contains
a point $y$ with $d_\sph(\north,y)=\arctan(R/n)$.
Thus $y\in L_{n,r_n}'$ and $\|n g_\north(y)\|=R$,
contradicting the preceding bound.
Consequently,
\[
L_{n,r_n}\subset
B_\sph(\north,\arctan(R/n))
\]
for all sufficiently large $n$. In particular,
its gnomonic projection is well-defined and
\[
n g_\north(L_{n,r_n})
=
n g_\north(L_{n,r_n}').
\]
This completes the outer approximation.

For the inner approximation, let $z\in Z_0^r$
and fix $\eps\in(0,1)$. Set
$z_\eps\coloneq(1-\eps)z$. Since
$\langle z,v_j\rangle\le s_j$, we have
\[
\langle z_\eps,v_j\rangle-s_j
\le-\eps s_j<0,
\qquad j=1,\ldots,m.
\]
Since there are only finitely many constraints
and all $s_j$ are strictly positive,
\Cref{lem:linear} implies that
\[
(1-\eps)Z_0^r
\subset n g_\north(L_{n,r_n}')
\]
for all sufficiently large $n$.
The outer and inner approximations yield
convergence of the Hausdorff distance, since $Z_0^r$ is compact
and $\eps>0$ can be chosen arbitrarily small.
Thus, under the Skorohod representation, we have
\[
d_H(n g_\north(L_{n,r_n}),Z_0^r)
\longrightarrow 0
\]
almost surely. Since the Skorohod representation
preserves the distributions of the point processes
$\xi_n$, this implies
\[
n g_\north(L_{n,r_n})
\xrightarrow{d} Z_0^r
\]
on the original probability space. The scaling relation \eqref{eq:Z_0_scaling} thus completes the proof.
\end{proof}



\section{Proofs of the limit theorems for area and perimeter}

We now turn to the proofs of the limit theorems for the
area and perimeter deviations. The first step is to use
\Cref{thm:zero_cell} to establish the joint convergence in distribution of the area and perimeter of the spherical $r$-dual.

\begin{proposition}\label{prop:limit_dual}
Under the assumptions of \Cref{thm:zero_cell},
\begin{equation*}
 \big(n\Per_\sph(L_{n,r_n}),\ n^2\Area_\sph(L_{n,r_n})\big)
\xrightarrow{d}
 \big(\Per(\tan(r/2)Z_{0}),\ \Area(\tan(r/2) Z_{0})\big),\qquad n\to\infty.
\end{equation*}
\end{proposition}
\begin{proof}
Write $C_{n,r_n}\coloneq n g_\north(L_{n,r_n})$.
Since area and perimeter are continuous functionals
on $\mathcal K(E)$ with respect to the Hausdorff
metric, the continuous mapping theorem and
\Cref{thm:zero_cell} yield
\[
\big(\Per(C_{n,r_n}),\,\Area(C_{n,r_n})\big)
\xrightarrow{d}
\big(\Per(\tan(r/2)Z_0),\,\Area(\tan(r/2)Z_0)\big),\qquad n\to\infty.
\]
It remains to compare the spherical area and perimeter
of $L_{n,r_n}$ with the corresponding Euclidean
functionals of its gnomonic image.
By \Cref{thm:zero_cell}, the sequence of random variables $R_n\coloneq\sup_{x\in C_{n,r_n}}\|x\|$
is tight. In particular, $\lim_{R\to\infty}\sup_n\PP(R_n>R)=0$.
By the expression for the spherical Riemannian metric
in gnomonic coordinates, see
\cite[Example~1.3]{BesauRosenThaele2021},
the spherical area and length elements at $w\in E$
are given by
\[
\frac{1}{(1+\|w\|^2)^{3/2}}\,\dd w
\qquad\text{and}\qquad
\frac{\sqrt{(1+\|w\|^2)\|u\|^2-\langle w,u\rangle^2}}
{1+\|w\|^2},
\]
respectively, where $u\in E$ is a tangent vector.
Thus, both elements differ from their Euclidean
counterparts by a factor $1+O_R(n^{-2})$,
uniformly for $w\in B(0,R/n)$ and, in the case
of the length element, uniformly in the direction
of $u$. 
Consequently, on the event that
$L_{n,r_n}\subset\S_\north$ and
$C_{n,r_n}\subset B(0,R)$, we have
\[
n^2\Area_\sph(L_{n,r_n})
=
\Area(C_{n,r_n})+O_R(n^{-2})
\qquad\text{and}\qquad
n\Per_\sph(L_{n,r_n})
=
\Per(C_{n,r_n})+O_R(n^{-2}).
\]
Here the error bounds are uniform, since
$\Area(C_{n,r_n})\leq\pi R^2$ and
$\Per(C_{n,r_n})\leq2\pi R$.
Together with the tightness of $R_n$ and the fact
that the exceptional event has probability tending
to zero, this completes the proof.
\end{proof}

\begin{proof}[Proof of Theorems~\ref{thm:geometric_fixed_radius} and \ref{thm:geometric_threshold_window}]
Assume $r_n\to r \in(0,\pi/2]$, allowing for the fixed-radius case $r_n\equiv r$. 

To derive the limiting distribution of the area and perimeter of $K_{n,r_n}$, we use two relationships that connect these geometric functionals of $K_{n,r_n}$ to its dual $L_{n,r_n}$. 
Namely, by \cite[Lemma~5]{NagyVigh2026}, the area and perimeter difference of $D_{r_n}$ and $K_{n,r_n}$ can be expressed as
\begin{align}
\begin{split}\label{eq:geometric_dual}
    \Delta \Area_{n,r_n} 
    & = \sin r_n \Per_\sph(L_{n,r_n}) - \cos r_n \Area_\sph(L_{n,r_n}), \\
    \Delta \Per_{n,r_n}
    & = \cos r_n \Per_\sph(L_{n,r_n}) + \sin r_n \Area_\sph(L_{n,r_n}).
\end{split}
\end{align}
For $r<\pi/2$, the perimeter term dominates in both
identities in \eqref{eq:geometric_dual}. Hence,
\Cref{prop:limit_dual} yields
\[
\big(n\Delta\Area_{n,r_n},\,n\Delta\Per_{n,r_n}\big)
\xrightarrow{d}
\big(\sin r\tan(r/2)\Per(Z_0),\,
\cos r\tan(r/2)\Per(Z_0)\big),\qquad n\to\infty.
\]
Using $\sin r\tan(r/2)=1-\cos r$, we obtain
\Cref{thm:geometric_fixed_radius} for $r<\pi/2$.

Now, if the sequence of radii converges to $r=\pi/2$, then the scaling of the summands containing $\cos r_n$ changes. Namely, 
$\cos r_n=(\pi/2-r_n)(1+o(1))$ as $n\to\infty$.
For the area deviation, 
this does not influence the order of the leading term, and we retain $n\Delta \Area_{n,r_n}\xrightarrow{d} (1-\cos\frac{\pi}{2})\Per(Z_0) = \Per(Z_0)$ as $n\to\infty$. 
For the perimeter deviation, the situation is different,
since the factor $\cos r_n$ tends to zero.
Writing $\delta_n\coloneq\pi/2-r_n$, \eqref{eq:geometric_dual} yields
\[
\Delta\Per_{n,r_n}
=
\frac{\cos r_n}{n}U_n
+
\frac{\sin r_n}{n^2}V_n,
\]
where $U_n\coloneq n\Per_\sph(L_{n,r_n})$ and $V_n\coloneq n^2\Area_\sph(L_{n,r_n})$. In addition, by \eqref{eq:geometric_dual},
\[
n\Delta\Area_{n,r_n}
=\sin r_n\,U_n-\frac{\cos r_n}{n}V_n.
\]
Using \Cref{prop:limit_dual} we have that
\[
(U_n,V_n)\xrightarrow{d}
(\Per(Z_0),\Area(Z_0)),\qquad n\to\infty.
\]
Moreover, $\cos r_n=\delta_n(1+o(1))$
and $\sin r_n\to 1$.

We distinguish three cases according to the
asymptotic behaviour of $n\delta_n$.
If $n\delta_n\to\infty$, then
\[
\frac{n}{\delta_n}\Delta\Per_{n,r_n}
=
\frac{\cos r_n}{\delta_n}U_n
+
\frac{\sin r_n}{n\delta_n}V_n
\xrightarrow{d}\Per(Z_0),\qquad n\to\infty.
\]
If $n\delta_n\to a\in(0,\infty)$, both terms
contribute to the limit, and
\[
n^2\Delta\Per_{n,r_n}
=
n\cos r_n\,U_n+\sin r_n\,V_n
\xrightarrow{d}
a\Per(Z_0)+\Area(Z_0).
\]
Finally, if $n\delta_n\to0$, including the case
$r_n\equiv\pi/2$, the first term vanishes
asymptotically, and
\[
n^2\Delta\Per_{n,r_n}
\xrightarrow{d}\Area(Z_0),\qquad n\to\infty.
\]
Since all the limiting random variables arise from
the joint convergence of $(U_n,V_n)$, the continuous
mapping theorem and Slutsky's lemma also yield the
asserted joint convergence. This completes the proof.
\end{proof}

\section*{AI disclosure}
ChatGPT 6 (OpenAI) was used during the initial exploration of the problem and suggested investigating the critical transition as the radius approaches \(\pi/2\). An initial AI-generated proof served as a starting point, and the details of the proofs presented in this paper were developed by the authors. ChatGPT was subsequently used to assist with language editing, checking the presentation of the arguments, and preparing the illustration. The authors take full responsibility for the mathematical content of the paper.

\section*{Funding information}
This research was supported by the Deutsche Forschungsgemeinschaft (DFG, German Research Foundation) via the Priority Programme \textit{Random Geometric Systems}. 
CT was also supported by the DFG Priority Programme \textit{Combinatorial Synergies.}

\bibliographystyle{plain}
\bibliography{references}

\end{document}